\documentclass[12pt]{amsart}
\usepackage[margin=1.5in]{geometry}
\usepackage{amsfonts, amsmath , parskip}
\usepackage[T1]{fontenc}
\usepackage{mathrsfs, enumitem}
\usepackage{dirtytalk,hyperref}
\usepackage[utf8]{inputenc}
\usepackage{amssymb}
\usepackage{amsfonts}
\usepackage{blindtext}
\usepackage{amsmath}
\usepackage{amsthm}
\usepackage{xcolor}
\colorlet{red}{black} 
\usepackage{hyperref}
\usepackage{csquotes}
\usepackage{tikz-cd}
\usepackage{graphicx}
\usepackage{pgfplots}
\pgfplotsset{compat=1.15}
\usepackage{mathrsfs}
\usetikzlibrary{arrows}

\allowdisplaybreaks[4]

\newtheorem{theorem}{Theorem}[section]
\newtheorem{lemma}[theorem]{Lemma}

\newtheorem{proposition}[theorem]{Proposition}

\theoremstyle{definition}

\newtheorem{example}[theorem]{Example}

\theoremstyle{remark}
\newtheorem{remark}[theorem]{Remark}
\theoremstyle{plain}
\newcommand{\ignore}[1]{}

\newcommand{\C}{\mathbb C}

\newcommand{\calM}{{\mathcal{M}}}

\newcommand{\norm}[1]{\lVert #1 \rVert}
\title[Maximal ergodic theorem]{Akcoglu's maximal ergodic theorem on non-commutative $L_p$-spaces}

\author{Hiranmoy Ghorui
}
\address{School of Mathematics, Indian Institute of Science Education and Research Thiruvananthapuram, Kerala 695551, India}
\email{hiran25@iisertvm.ac.in}

\author[Hong]{Guixiang Hong}
\address{Institute for Advanced Study in Mathematics, Harbin Institute of Technology, Harbin 150001, China}
\email{gxhong@hit.edu.cn}

\author{Samya Kumar Ray
}
\address{The Institute of Mathematical Sciences, 4th Cross Street, CIT Campus, Taramani, Chennai, Tamil Nadu 600113, India \\ Homi Bhabha National Institute, Training School Complex, Anushakti Nagar, Mumbai 400094, India}
\email{samya@imsc.res.in}

\date{}
\begin{document}
\begin{abstract}
Let $1<p<\infty$, and let $(\calM,\tau)$ be a semifinite von Neumann algebra equipped with a normal faithful semifinite trace $\tau$. Let $T:L_p(\calM)\to L_p(\calM)$ be a positive contraction on the associated non-commutative $L_p$-space. In this article, we prove the maximal ergodic inequality
\[
\norm{(M_n(T)x)_{n\ge1}}_{L_p(\calM;\ell_\infty)}\le C_p\norm{x}_p
\]
for all $x\in L_p(\calM)$, where $C_p$ is a positive constant depending only on $p$. Our argument avoids the use of dilation, which is unavailable for general positive contractions in the non-commutative setting, and yields a completely new proof of Akcoglu's maximal ergodic theorem even in the classical setting.
\end{abstract}
\maketitle
\section{Introduction and main result}
Let $\calM$ be a von Neumann algebra equipped with a normal faithful semifinite trace $\tau$. For $1\le p<\infty$, let $L_p(\calM)$ denote the associated non-commutative $L_p$-space. If $T:L_p(\calM)\to L_p(\calM)$ is a bounded linear operator, the time averages associated to $T$ are defined by
\[
M_n(T):=\frac1n\sum_{j=0}^{n-1}T^j,\qquad n\ge1.
\]
A fundamental question in both classical and non-commutative ergodic theory concerns the pointwise convergence of the time averages in the classical setting and their b.a.u. or a.u. convergence in the non-commutative setting. A maximal inequality for the time averages allows one to extend pointwise convergence from a suitable dense subspace to the whole space. This is known as the Banach principle in the classical setting, and a similar phenomenon occurs in the non-commutative setting (see \cite{JungeXu} and \cite{HongLiaoWang}). The classical theory begins with Birkhoff's pointwise ergodic theorem \cite{Birkhoff}, which can be obtained from Wiener's maximal ergodic inequality \cite{Wiener}. Dunford and Schwartz \cite{DunfordSchwartz} established maximal ergodic inequalities for time averages corresponding to positive operators that are contractions on both $L_1$ and $L_\infty$, obtaining strong-type $(p,p)$ maximal inequalities for every $1<p<\infty$ and weak-type $(1,1)$ inequalities for $p=1$.

The most general result in this direction in the classical setting is due to Akcoglu \cite{Akcoglu}, who proved maximal ergodic inequalities for time averages corresponding to positive contractions on a single $L_p$-space for every $1<p<\infty$. More precisely, if $T$ is a positive contraction on $L_p(\Omega,\mu)$ for a fixed $1<p<\infty$, then
\[
\left\|\sup_{n\ge1}|M_n(T)f|\right\|_p
\le\frac{p}{p-1}\|f\|_p,
\qquad f\in L_p(\Omega,\mu).
\]
Akcoglu's argument uses dilation to reduce the problem to positive isometries, for which Ionescu Tulcea \cite{IonescuTulcea} had already proved a maximal inequality. Kan \cite[Theorem~5.2]{Kan} obtained a maximal inequality for power-bounded operators $T$ for which both $T$ and $T^*$ are Lamperti operators, that is, operators which preserve disjointness of supports. He also constructed an isometric dilation for Lamperti contractions \cite[Theorem~4.4]{Kan}, modeled over the construction of isometric dilation of a contraction on a Hilbert space \cite{SzNagyFoias}.

Motivated by quantum mechanics, operator algebra theory shaped the development of non-commutative mathematics in the twentieth century. The connection between ergodic theory and von Neumann algebras goes back to Murray and von Neumann's work on rings of operators \cite{MurrayVonNeumann}. Lance \cite{Lance} initiated the systematic study of non-commutative pointwise ergodic theorems. Conze and Dang-Ngoc \cite{ConzeDangNgoc} and K\"ummerer \cite{Kummerer} obtained further results, and Yeadon \cite{Yeadon} proved a weak-type $(1,1)$ maximal ergodic inequality. The strong-type maximal inequality for positive Dunford--Schwartz operators on non-commutative $L_p$-spaces, however, remained open for many years. One of the main difficulties in formulating the strong-type $L_p$-maximal inequality is that even a finite family of positive operators need not have a least upper bound in the natural order of operators, which is $a\leq b$ if and only if $b-a\geq 0$. Remarkable advances in operator space theory led Pisier \cite{PisierVector} to develop non-commutative vector-valued $L_p$-spaces for injective von Neumann algebras. Later Junge \cite{JungeDoob} extended his construction to arbitrary von Neumann algebras and used it to prove the non-commutative Doob inequality. In a ground-breaking work Junge and Xu \cite[Theorem~0.1(i)]{JungeXu} then established the non-commutative Dunford--Schwartz strong-type $(p,p)$-maximal inequality for ergodic averages for all $1<p<\infty$. For further developments in non-commutative ergodic theory, maximal inequalities, and related topics in non-commutative harmonic analysis, we refer the readers to~\cite{AnantharamanDelaroche}, \cite{Bekjan}, \cite{GhoruiMondalRay}, \cite{HongBalls}, \cite{HongLaiRayXu}, \cite{HongLiRicardWang}, \cite{HongLiaoWang}, \cite{HongLiuRayXuLamperti}, \cite{HongLiuXu}, \cite{HongRaySemisimple}, \cite{HongRayWang}, \cite{HongWangWang}, \cite{MeiHardy}, \cite{PalaiRayPeripheral}.

The non-commutative Dunford--Schwartz theorem of Junge and Xu assumes that $T$ is positive and contractive on both $L_1(\calM)$ and $L_\infty(\calM)$. Due to Riesz-Thorin complex interpolation, this class of operators extends as a positive contraction for all $1\leq p\leq \infty.$  What happens if $T$ is a positive contraction on a single space $L_p(\calM)$ for a fixed $1<p<\infty$? This question has naturally appeared after the seminal paper \cite{JungeXu}. It has been circulated in the community of non-commutative analysis for a while since a similar isometric dilation as that was used in Ackoglu's proof needs not to exist in the non-commutative setting. Indeed, for $1<p<\infty$ with $p\ne2$, Junge and Le Merdy \cite{JungeLeMerdy} constructed a completely positive complete contraction on the Schatten class $S_p$ that does not admit an isometric dilation.

Along this research line, Hong, Ray, and Wang made important progress by proving the maximal inequality for positive isometries \cite[Theorem~5.1]{HongRayWang}, the strong operator closure of the convex hull of positive Lamperti contractions \cite[Theorem~1.3]{HongRayWang}, power-bounded positive operators $T$ for which both $T$ and $T^*$ are Lamperti on non-commutative $L_p$-space associated to a finite von Neumann algebra \cite[Theorem~1.4]{HongRayWang}, etc., and then explicitly asked in \cite[Question~1.1]{HongRayWang}
\begin{quote}
\textquotedblleft Given $1<p<\infty$ and a positive contraction $T$ on $L_p(\calM)$. Does there exist a positive constant $C$, such that
\[
\left\|\left(\frac{1}{n+1}\sum_{k=0}^{n}T^kx\right)_{n\ge0}\right\|_{L_p(\calM;\ell_\infty)}
\le C\|x\|_p
\]
for all $x\in L_p(\calM)$?\textquotedblright
\end{quote}
 In this paper, we answer the question for all positive contractions.

\begin{theorem}\label{thm:main}
Let $1<p<\infty$ and let $T:L_p(\calM)\to L_p(\calM)$ be a positive contraction. There is a finite constant $C_p$, depending only on $p$, such that
\begin{equation}\label{eq:main}
\norm{(M_n(T)x)_{n\ge1}}_{L_p(\calM;\ell_\infty)}\le C_p\norm{x}_p,
\qquad x\in L_p(\calM).
\end{equation}
\end{theorem}
If $C_p^+$ is a constant such that inequality \eqref{eq:main} holds with $C_p^+$ for $x\geq 0$, we may take $C_p\simeq C_p^+$. For $p\ge2$, one can obtain inequality \eqref{eq:main} so that $C_p^+=p/(p-1)$. We discuss the behaviour of the constant in details in Remark \eqref{re:behaveconst}.

We refer the reader to Section~2 for any unexplained notation used in the introduction.
\subsection*{Methodology}
Our method is motivated by Asmar and Montgomery-Smith's proof of the dual Doob inequality \cite[Theorem~3.1, first proof]{AsmarMontgomerySmith}. We first recall their argument in the classical setting and then explain how to adapt it to ergodic averages. We remark that Langowski, Mirek, Wright, and Wr\'obel \cite[Theorem~2.1]{LangowskiMirekWrightWrobel} used duality to prove the maximal inequality for symmetric ergodic averages of an invertible measure-preserving transformation, which was one of several applications of duality in their paper. However, our proof is completely different from theirs; nonetheless, the dual formulation is one of the key components of our proof.

Fix $1<p<\infty$, put $q=p'=p/(p-1)$, and let $f_1,\ldots,f_N$ be nonnegative functions in $L_q(\Omega,\mu)$. Write $F=\sum_{n=1}^N f_n$. Both the dual arguments use the following simple scalar inequality
\begin{equation}\label{eq:scalar-inequality}
 b^q-a^q\le q(b-a)b^{q-1}
 \qquad(0\le a\le b).
\end{equation}

\smallskip\noindent\textit{The dual Doob inequality.}
Let $E_n$ denote conditional expectation
with respect to $\mathcal F_n$, where $\mathcal F_1\subseteq\cdots\subseteq
\mathcal F_N$ is a filtration. Following Asmar and Montgomery-Smith \cite[pp.~72--73]{AsmarMontgomerySmith}, set $D_0=0$ and
$D_n=\sum_{j=1}^n E_j f_j$. Then
\[
\begin{aligned}
 \norm{D_N}_q^q
 &=\sum_{n=1}^N\int_\Omega (D_n^q-D_{n-1}^q)
       &&\text{(telescoping)}\\
 &\le q\sum_{n=1}^N\int_\Omega (E_n f_n)D_n^{q-1}
       &&\text{(scalar inequality \eqref{eq:scalar-inequality})}\\
 &=q\sum_{n=1}^N\int_\Omega f_n E_n(D_n^{q-1})
       &&\text{(duality)}\\
 &=q\sum_{n=1}^N\int_\Omega f_n D_n^{q-1}
       &&\text{(martingale property and $\mathcal{F}_n$\text{-measurability})}\\
 &\le q\int_\Omega F D_N^{q-1}
       &&(\text{majorization}\ D_n\le D_N)\\
 &\le q\norm{F}_q\norm{D_N}_q^{q-1}
       &&\text{(H\"older).}
\end{aligned}
\]
This gives $\norm{D_N}_q\le q\norm{F}_q$. The usual duality $L_p(\Omega;\ell_\infty^N)^*\cong L_q(\Omega;\ell_1^N)$ then gives Doob's maximal inequality for martingales.

\smallskip\noindent\textit{The dual ergodic inequality.}
 Our proof for maximal ergodic inequality also starts from duality and proceeds by a telescoping argument as the above. We explain exactly what differs in our situation and how to overcome those difficulties.

Let $T:L_p(\Omega,\mu)\to L_p(\Omega,\mu)$ be a positive contraction, and let $U=T^*$. Put $B_n=\sum_{j=1}^n M_j(U)f_j$ and $B_0=0$.
If we mimic the proof of the dual Doob inequality, with $D_n$ replaced by $B_n,$ the first three
lines give
\[
 \norm{B_N}_q^q
 \le q\sum_{n=1}^N\int (M_n(U)f_n)B_n^{q-1}
 =q\sum_{n=1}^N\int f_n M_n(T)(B_n^{q-1}).
\]
To take the fourth step, we would need $M_n(T)(B_n^{q-1})=B_n^{q-1}$. 
This identity can fail even for a measure-preserving shift.
\begin{example}
Let $\Omega=\{0,1\}$ with $\mu(\{0\})=\mu(\{1\})=\tfrac12$, and let
$T(a,b)=(b,a)$ be the measure-preserving shift. Then $U=T^*=T$.
Take $q=2$, $n=2$, and $f_1=f_2=\mathbf{1}_{\{0\}}=(1,0)$. We have
\[
B_2=M_1(U)f_1+M_2(U)f_2
=(1,0)+\tfrac12\bigl((1,0)+(0,1)\bigr)
=\left(\tfrac32,\tfrac12\right).
\]
Since $q-1=1$,
\[
M_2(T)(B_2^{q-1})
=\tfrac12(B_2+TB_2)
=(1,1)
\neq \left(\tfrac32,\tfrac12\right)
=B_2^{q-1}.
\]
\end{example}
The key adjustment of the proof of dual Doob's inequality is to obtain a telescoping sum adapted to $U$. To this end we rewrite $B_N$. Put 
$S_k=\sum_{n=k+1}^N f_n/n$, with $S_N=0$. Then summation by parts gives
\[
 B_N=\sum_{k=0}^{N-1}U^k S_k .
\]
For the ergodic telescoping sum, define
\[
 D_k=\sum_{j=0}^{N-1-k}U^jS_{k+j}\quad(0\le k<N),\qquad D_N=0.
\]
We have the recursion relation $D_k=S_k+UD_{k+1}$ and $D_0=B_N$. Since $S_k\ge S_{k+1}$ and $U$
is positive, we have $D_k\ge D_{k+1}$.
Moreover, $\sum_{k=0}^{N-1}S_k=F$. Summing over $0\le k<N$, we obtain
\begin{align}
 \norm{D_0}_q^q
 &=\sum_{k=0}^{N-1}\bigl(\norm{D_k}_q^q-\norm{D_{k+1}}_q^q\bigr)
       &&\text{(telescoping)}\notag\\
 &\le\sum_{k=0}^{N-1}\int\bigl(D_k^q-(UD_{k+1})^q\bigr)
       &&\text{(contractivity)}\notag\\
 &\le q\sum_{k=0}^{N-1}\int S_kD_k^{q-1}
       &&\text{(scalar inequality \eqref{eq:scalar-inequality})}\notag\\
 &\le q\int F D_0^{q-1}
       &&(\text{majorization, } D_k\le D_0)\label{eq:comm-majorization}\\
 &\le q\norm{F}_q\norm{D_0}_q^{q-1}
       &&\text{(H\"older).}\notag
\end{align}
This gives
$\Bigl\|\sum_{n=1}^N M_n(U)f_n\Bigr\|_q\le q\,\|F\|_q$ and the proof of the ergodic maximal inequality can now be concluded using duality in the commutative setting.

Now we describe how the above-mentioned proof can be adapted into the non-commutative setting with some more additional effort.
\begin{itemize}
    \item[(i)] \textbf{Replacement of the scalar inequality.}
    The trace inequality \eqref{eq:trace-power} of Sukochev and Zhou
    \cite[Lemma~10]{SukochevZhou} plays the role of the
    scalar inequality \eqref{eq:scalar-inequality}. Applying it to
    $a=UD_{k+1}$ and $b=D_k$ yields the telescoping estimate in
    Lemma~\ref{lem:energy}.

    \item[(ii)] \textbf{Duality of non-commutative vector-valued norms.}
    It is well known, and as mentioned earlier, that to formulate
    non-commutative strong-type $(p,p)$-inequalities one needs the
    non-commutative vector-valued $L_p$-space $L_p(\calM;\ell_\infty^N)$.
    As in the classical setting for $1<p<\infty$, these spaces have
    preduals, as established in
    \cite[Proposition~2.1 and Remark~2.4]{JungeXu}:
    \[
        L_p(\calM;\ell_\infty^N)^*\cong L_q(\calM;\ell_1^N),
        \qquad q=p'.
    \]
    For positive sequences, this gives \eqref{eq:duality}. Junge used
    this duality to deduce the non-commutative Doob maximal inequality
    from its dual form \cite[Proposition~3.6 and Lemma~3.9]{JungeDoob}.
    Sukochev and Zhou apply the same formula to their sharp dual estimate.
    For positive elements in a finite tracial von Neumann algebra, they
    obtain the optimal constant $p'$ in the non-commutative Doob maximal
    inequality for $2\le p\le\infty$
    \cite[Theorem~2 and Corollary~5]{SukochevZhou}.

    \item[(iii)] \textbf{Majorization.}
    For a decreasing sequence of positive measurable functions $D_0\ge\cdots\ge D_N=0$,
    the pointwise maximum is $D_0$, so $L_q$-norm of the maximal function is also $\norm{D_0}_q$.
    Taking the power $q-1$ preserves the pointwise order. Thus
    $D_k^{q-1}\le D_0^{q-1}$, which gives the majorization step in
    \eqref{eq:comm-majorization}.

    For a decreasing sequence of positive operators,
    $\norm{(D_k)_{0\le k<N}}_{L_q(\calM;\ell_\infty^N)}=\norm{D_0}_q$
    still follows from \eqref{eq:majorant}. The difficulty arises when
    we take powers. For $1<q\le2$, the L\"owner--Heinz inequality gives
    $D_k^{q-1}\le D_0^{q-1}$. For $q>2$, this order inequality can fail.
    Since $D_0^{q-1}$ is itself a term of the sequence,
    $\norm{D_0^{q-1}}_{q'}$ is a lower bound for its maximal $L_{q'}$-norm.
    Lemma~\ref{lem:tails}, which uses an inequality of Hong, Li, Ricard,
    and Wang \cite[Proposition~4.4]{HongLiRicardWang}, gives also the upper bound
    \[
        \norm{(D_k^{q-1})_{0\le k<N}}_{L_{q'}(\calM;\ell_\infty^N)}
        \le A_q\norm{D_0^{q-1}}_{q'}
        = A_q\norm{D_0}_q^{q-1}.
    \]
    Here $A_q$ depends only on $q$, and one may take $A_q=1$ for
    $1<q\le2$. The common majorant $H$ in \eqref{eq:H} takes the place
    of $D_0^{q-1}$ in \eqref{eq:comm-majorization}.
\end{itemize}

\subsection*{Organization of the manuscript}
Section~2 collects the needed background on non-commutative maximal norms and records several auxiliary estimates for positive tails, including Lemma~\ref{lem:tails}. In Section~3 we establish the key dual estimate and use it to complete the proof of Theorem~\ref{thm:main}.

\section{Maximal norms and positive tails}
For $1\le p<\infty$, the space $L_p(\calM;\ell_\infty)$ consists of sequences $x=(x_k)_k$ admitting a factorization
\[
x_k=az_kb,\qquad a,b\in L_{2p}(\calM),\qquad (z_k)_k\subset\calM,\quad \sup_{k\geq 1}\norm{z_k}_\infty<\infty.
\]
equipped with the norm  \[\|x\|_{L_p(\calM,\ell_\infty)}:=\norm{a}_{2p}\,\sup_{k\geq 1}\norm{z_k}_\infty\,\norm{b}_{2p}\] where the infimum  is taken over all possible factorizations. For a sequence of length $N$, we define $L_p(\calM;\ell_\infty^N)$ with the exact same definition. For a positive sequence, the norm satisfies \cite{JungeXu}
\begin{equation}\tag{2.1}\label{eq:majorant}
\norm{(x_k)_k}_{L_p(\calM;\ell_\infty)}=\inf\{\norm{a}_p: a\in L_p(\calM)_+,\ x_k\le a\text{ for all }k\}.
\end{equation}

We shall use two further properties from Junge and Xu \cite[Proposition 2.1]{JungeXu}. For $1<p<\infty$ and a finite positive sequence $(x_k)_{k=1}^N$,
\begin{equation}\tag{2.2}\label{eq:duality}
\begin{aligned}
&\norm{(x_k)_{k=1}^N}_{L_p(\calM;\ell_\infty^N)}\\
&\quad=\sup\left\{\sum_{k=1}^N\tau(x_ky_k): y_k\in L_{p'}(\calM)_+,\ \norm{\sum_{k=1}^Ny_k}_{p'}\le1\right\}.
\end{aligned}
\end{equation}
Moreover, for an infinite sequence $(x_k)_{k\geq 1}\subseteq L_p(\calM)$, $(x_k)_{k\geq 1}\in L_p(\calM,\ell_\infty)$ if and only if $\sup\limits_{N\ge 1}\norm{(x_k)_{k=1}^N}_{L_p(\calM;\ell_\infty^N)}<\infty,$ and in this case we have 
\begin{equation}\tag{2.3}\label{eq:infinite}
\norm{(x_k)_{k\ge 1}}_{L_p(\calM;\ell_\infty)}=\sup_{N\ge 1}\norm{(x_k)_{k=1}^N}_{L_p(\calM;\ell_\infty^N)}.
\end{equation}
We shall use the following result of Hong, Li, Ricard, and Wang which was proved for finite von Neumann algebras but the same proof also works for the semifinite case as well.
\begin{proposition}[\cite{HongLiRicardWang}, Proposition 4.4]\label{prop:positive-tails}
Let $\ell\ge2$ and $N\ge1$ be integers, and let
\[
\frac12<p_1,\ldots,p_\ell\le\infty,\qquad \frac1s=\sum_{j=1}^\ell\frac1{p_j},\qquad s>1.
\]
For $0\le i\le N$ and $1\le j\le\ell$, choose $a_i^{(j)}\in L_{p_j}(\calM)_+$ and $\xi_i^{(j)}\in\C$ with $|\xi_i^{(j)}|\le1$. Put
\[
X_i^{(j)}=\sum_{h=i+1}^N\xi_h^{(j)}a_h^{(j)}.
\]
Then
\[
\norm{(X_i^{(1)}\cdots X_i^{(\ell)})_{i=0}^N}_{L_s(\calM;\ell_\infty^{N+1})}
\le C_{p_1,\ldots,p_\ell}\prod_{j=1}^\ell\norm{\sum_{i=0}^Na_i^{(j)}}_{p_j},
\]
where $C_{p_1,\ldots,p_\ell}$ depends only on $p_1,\ldots,p_\ell$.
\end{proposition}

We record the following consequence which will be crucial in our proof.
\begin{lemma}\label{lem:tail-powers}
Let $m\ge2$ be an integer and let $m<q<\infty$. Suppose that
$D_0,\ldots,D_N\in L_q(\calM)_+$ satisfy $D_0\ge D_1\ge\cdots\ge D_N=0$.
Then
\[
\norm{(D_i^m)_{0\le i<N}}_{L_{q/m}(\calM;\ell_\infty^N)}
\le K_{q,m}\norm{D_0}_q^m,
\]
where $K_{q,m}$ depends only on $q$ and $m$.
\end{lemma}
\begin{proof}
For each $1\le k\le m$, set $a_0^{(k)}=0$ and
\[
a_j^{(k)}=D_{j-1}-D_j\ge 0,\qquad 1\le j\le N.
\]
Take $\xi_j^{(k)}=1$ for all $j,k$. Since $D_N=0$, for every $0\le i\le N$ and $1\le k\le m$ we have
\[
\begin{aligned}
X_i^{(k)}&=\sum_{j=i+1}^N a_j^{(k)}
=\sum_{j=i+1}^N(D_{j-1}-D_j)=D_i.
\end{aligned}
\]
Thus $X_i^{(1)}\cdots X_i^{(m)}=D_i^m$ and
$\sum_{j=0}^N a_j^{(k)}=D_0$ for each $k$.
Now we use Proposition~\ref{prop:positive-tails} with $\ell=m$, $p_1=\cdots=p_m=q$
and $s=q/m>1$ which gives the stated bound with $K_{q,m}=C_{q,\ldots,q}$.
\end{proof}

\begin{lemma}\label{lem:tails}
Let $1<q<\infty$. Then there is a finite constant $A_q>0$, depending only on $q$, with the following property. If
\[
D_0\ge D_1\ge\cdots\ge D_N=0,\qquad D_k\in L_q(\calM)_+,
\]
then, for every $\varepsilon>0$, there exists $H\in L_{q'}(\calM)_+$ such that
\begin{equation}\tag{2.4}\label{eq:H}
D_k^{q-1}\le H\quad(0\le k<N),\qquad\norm{H}_{q'}\le(A_q+\varepsilon)\norm{D_0}_q^{q-1}.
\end{equation}
One may take $A_q=1$ when $1<q\le2$.
\end{lemma}
\begin{proof}
If $1<q\le2$, the L\"owner--Heinz inequality gives $D_k^{q-1}\le D_0^{q-1}$, so we may take $H=D_0^{q-1}$.
Suppose that $q>2$ and put $m=\lceil q-1\rceil\geq 2$. Set $\theta=\frac{(q-1)}{m}\in(0,1]$ and $t=\frac{q}{\theta}=\frac{qm}{q-1}$. So $m<t<\infty$ and the L\"owner--Heinz inequality gives, 
\[
D_0^{\theta}\ge D_1^{\theta}\ge\cdots\ge D_N^{\theta}=0,\qquad D_k^{\theta}\in L_t(\calM)_{+}.
\]
Now, we obtain that $(D_k^{\theta})^m=D_k^{q-1}$ and $\frac{t}{m}=\frac{q}{q-1}=q'$. Also we have $\norm{D_0^\theta}_{t}^m=\norm{D_0}_q^{\theta m}=\norm{D_0}_q^{q-1}$.\\
Now applying Lemma \ref{lem:tail-powers} on the positive decreasing sequence $(D_k^\theta)_{k=0}^N$ gives,
\begin{equation}\tag{2.5}\label{eq:K_t,m}
\norm{(D_k^{q-1})_{0\le k<N}}_{L_{q'}(\calM;\ell_\infty^N)}
\le K_{t,m}\norm{D_0}_q^{q-1}.
\end{equation}
we set \[A_q=K_{\frac{qm}{q-1},m},\qquad m=\lceil q-1\rceil.\]\\
Thus, by \eqref{eq:majorant} on $\eqref{eq:K_t,m}$ we obtain our required result. 
\end{proof}

The following lemma was proved for a finite von Neumann algebra but the same proof also works for the semifinite case.
\begin{lemma}[{\cite[Lemma~10]{SukochevZhou}}]\label{lem:trace-power}
Let $1<q<\infty$. If $a,b\in L_q(\calM)_+$ satisfy $a\le b$, then
\begin{equation}\tag{2.6}\label{eq:trace-power}
 \tau(b^q-a^q)\le q\,\tau((b-a)b^{q-1}).
\end{equation}
\end{lemma}
\section{The dual estimate and proof of the theorem}
We first establish the energy estimate used in the proof.
\begin{lemma}\label{lem:energy}
Let $1<q<\infty$, let $U:L_q(\calM)\to L_q(\calM)$ be a positive contraction, and let $S_0\ge S_1\ge\cdots\ge S_N=0$ belong to $L_q(\calM)_+$. Define
\[
D_k=\sum_{j=0}^{N-1-k}U^jS_{k+j}\quad(0\le k<N),\qquad D_N=0.
\]
Then we have
\begin{equation}\tag{3.1}\label{eq:recursion}
D_0\ge D_1\ge\cdots\ge D_N=0,\qquad D_k=S_k+UD_{k+1},
\end{equation}
and
\begin{equation}\tag{3.2}\label{eq:energy}
\norm{D_0}_q^q\le q\sum_{k=0}^{N-1}\tau(S_kD_k^{q-1}).
\end{equation}
\end{lemma}
\begin{proof}
It is easy to see that $D_k=S_k+UD_{k+1}$. In particular, we get
$D_{N-1}=S_{N-1}\ge D_N=0$. For $0\le k<N-1$,
\[
 D_k-D_{k+1}=(S_k-S_{k+1})+U(D_{k+1}-D_{k+2}).
\]
Since $S_k\ge S_{k+1}$ and $U$ is positive, a successive application of the these observations
gives \eqref{eq:recursion}.

Now $0\le UD_{k+1}\le D_k$ and $D_k-UD_{k+1}=S_k$. Apply
\eqref{eq:trace-power} with $a=UD_{k+1}$ and $b=D_k$. Summing over
$0\le k<N$ gives
\[
\begin{aligned}
 \norm{D_0}_q^q
 &=\sum_{k=0}^{N-1}\bigl(\norm{D_k}_q^q-\norm{D_{k+1}}_q^q\bigr)
       &&\text{(telescoping)}\\
 &\le\sum_{k=0}^{N-1}\tau\bigl(D_k^q-(UD_{k+1})^q\bigr)
       &&\text{(contractivity)}\\
 &\le q\sum_{k=0}^{N-1}\tau(S_kD_k^{q-1})
       &&\text{(Lemma~\ref{lem:trace-power}).}
\end{aligned}
\]
This proves \eqref{eq:energy}.
\end{proof}

\begin{proof}[Proof of Theorem~\ref{thm:main}]
Put $q=p'$ and let $U=T^*:L_q(\calM)\to L_q(\calM)$ be the adjoint of $T.$ It is easy to see that $U$ is also a positive contraction on $L_q(\calM)$. Fix $N\ge1$ and $f_1,\ldots,f_N\in L_q(\calM)_+$. Set
\begin{equation}\tag{3.3}\label{eq:S_k}
S_k=\sum_{n=k+1}^N\frac{f_n}{n}\quad(0\le k<N),\qquad S_N=0,
\end{equation}
and define
\[
D_k=\sum_{j=0}^{N-1-k}U^jS_{k+j}\quad(0\le k<N),\qquad D_N=0.
\]
By \eqref{eq:S_k}, $S_{n-1}-S_n=f_n/n$. By the Abel summation
formula, we obtain
\begin{equation}\tag{3.4}\label{eq:identities}
 D_0=\sum_{n=1}^N M_n(U)f_n,\qquad
 \sum_{k=0}^{N-1}S_k=\sum_{n=1}^N f_n=:F.
\end{equation}
By Lemma~\ref{lem:tails}, for every $\varepsilon>0$ there is $H\in L_{q'}(\calM)_+$ satisfying \eqref{eq:H}. Therefore, Lemma~\ref{lem:energy} and H\"older's inequality now give
\[
\begin{aligned}
\norm{D_0}_q^q
&\le q\sum_{k=0}^{N-1}\tau(S_kD_k^{q-1})\le q\sum_{k=0}^{N-1}\tau(S_kH)\\
&=q\tau(FH)\le q\norm{F}_q\norm{H}_{q'}\\
&\le q(A_q+\varepsilon)\norm{F}_q\norm{D_0}_q^{q-1}.
\end{aligned}
\]
If $D_0\ne0$, divide by $\norm{D_0}_q^{q-1}$ and let $\varepsilon\downarrow0$. The case $D_0=0$ is immediate. Using \eqref{eq:identities}, we obtain
\begin{equation}\tag{3.5}\label{eq:dual}
\Bigl\lVert\sum_{n=1}^N M_n(U)f_n\Bigr\rVert_q\le qA_q\,\Bigl\lVert\sum_{n=1}^N f_n\Bigr\rVert_q.
\end{equation}
For $x\in L_p(\calM)_+$, apply \eqref{eq:duality} and \eqref{eq:dual} to obtain
\[
\begin{aligned}
&\norm{(M_n(T)x)_{1\le n\le N}}_{L_p(\calM;\ell_\infty^N)}\\
&\quad=\sup_{\substack{f_n\in L_q(\calM)_+\\\ \norm{\sum_n f_n}_q\le1}}\sum_{n=1}^N\tau((M_n(T)x)f_n)\\
&\quad=\sup_{\substack{f_n\in L_q(\calM)_+\\\ \norm{\sum_n f_n}_q\le1}}\tau\left(x\sum_{n=1}^N M_n(U)f_n\right)\le qA_q\norm{x}_p.
\end{aligned}
\]
Therefore, by \eqref{eq:infinite} we obtain the required maximal inequality for positive $x\in L_p(\mathcal M)_{+}$ with constant $C_p^+=qA_q$. From this obtaining the desired maximal inequality \eqref{eq:main} is standard (see \cite{JungeXu}).
\end{proof}
\begin{remark}\label{re:behaveconst}
For $p\geq 2$, we have  $A_q=1$. So $C_p^+=qA_q=q=\frac{p}{p-1}.$\\
For $1<p<2$, our proof gives
\[
C_p^+=qK_{t,m},\qquad q=\frac{p}{p-1},\quad m=\lceil q-1\rceil,\qquad t=\frac{qm}{q-1}.
\]
 Junge and Xu \cite[Theorems 0.1(i) and 4.1]{JungeXu} show that the optimal constant for the noncommutative strong $(p,p)$ maximal ergodic inequality for noncommutative Dunford--Schwartz (or Junge-Xu) class has order $(p-1)^{-2}$ as $p\downarrow1$. Since this class is contained in the class of Theorem~\ref{thm:main}, any constants $A_q$ valid in Lemma~\ref{lem:tails} must satisfy $A_q\gtrsim q$ as $q\to\infty$. Thus the factor $A_{q}$ cannot be omitted in the range $q>2$. \textcolor{red}{After tracking the constants leading to \cite[Proposition 4.4]{HongLiRicardWang}  we get 
$ 
K_{t,m}\leq \left(\prod_{j=1}^{m} D_{t/j}\right),
$ where $D_{s}$ denotes the positive maximal non-commutative Doob constant. Thus,
\[
C_p^+\leq 
q\left(\prod_{j=1}^{m} D_{t/j}\right).
\]
We obtain that $t-m=\frac{m}{q-1}\geq 1$. Thus, for every $1\leq j\leq m$ we have $t-j\geq m-j+1$.
By \cite[Theorem 4.1]{JungeXu} gives the estimate $D_s\leq C_0(\frac{s}{s-1})^2$, for every $1<s<\infty$ and the  absolute constant $C_0\geq 1$ is independent of $s$ .\\
Thus,
\[
C_p^+\le q C_0^m\left(\frac{t^m}{(t-1)(t-2)\cdots(t-m)}\right)^2\le q C_0^m
\left(\frac{t^m}{m!}\right)^2.
\]
Now Stirling’s formula gives, \(m! \ge \sqrt{2\pi m}\left(\frac{m}{e}\right)^m\). Then we get,
\[
C_p^+\le \frac{q}{2\pi m}(C_0 e^2)^m\left(1+\frac{1}{q-1}\right)^{2m}.
\]
As, $q-1\leq m<q$ and $q>2$ this implies  $\frac{q}{m}\leq \frac{q}{q-1}<2$  and 
\[
\left(1+\frac{1}{q-1}\right)^{2m}
\le e^{\frac{2m}{q-1}}
\le e^4.
\]
Hence for all $1<p<2$,
\[
C_p^+ \le \frac{e^4}{\pi}(C_0 e^2)^{\frac{p}{p-1}}.
\]
}
\end{remark}
\section*{Acknowledgements}
 The first-named author thanks The Institute of Mathematical Sciences for its hospitality and support during several visits, which contributed to the development of this work. 
The second-named author was partially supported by the National Natural Science Foundation of China (Grant Nos.~12325105, W2441002, and W2611005).
The third-named author acknowledges the support of
 the Prime Minister Early Career Research Grant
(ANRF/\allowbreak ECRG/\allowbreak 2024/\allowbreak 000699/\allowbreak PMS), and the ANRF-MATRICS grant
ANRF/\allowbreak ARGM/\allowbreak 2025/\allowbreak 000895/\allowbreak MTR.

\section*{Use of AI tools}
The authors used GPT-6.2-Astra to support their research on this topic and to help polish and edit the manuscript (including \LaTeX{} typesetting). They examined and further developed ideas suggested by the model, verified the proofs, and accept full responsibility for the paper's content. 


\end{document}